\documentclass[10pt,a4paper]{amsart}
\usepackage[T1]{fontenc}
\usepackage{amsmath,amssymb,amsthm,booktabs,microtype}
\usepackage[colorlinks=true,linkcolor=blue,citecolor=blue,urlcolor=blue]{hyperref}
\allowdisplaybreaks[2]
\newtheorem{thm}{Theorem}[section]
\newtheorem{pro}[thm]{Proposition}
\newtheorem{mainthm}{Theorem}

\theoremstyle{definition}
\newtheorem{dfn}[thm]{Definition}
\numberwithin{equation}{section}
\newcommand{\Q}{\mathbb Q}
\newcommand{\Z}{\mathbb Z}
\newcommand{\F}{\mathbb F}
\newcommand{\Fp}{\mathbb F_p}
\newcommand{\Fq}{\mathbb F_q}
\newcommand{\Zp}{\mathbb Z_p}
\newcommand{\mff}{\mathfrak f}
\newcommand{\mfp}{\mathfrak p}
\newcommand{\mcO}{\mathcal O}
\newcommand{\grL}{\operatorname{gr}L}
\DeclareMathOperator{\gr}{gr}

\usepackage[colorinlistoftodos]{todonotes}

\title[Non-uniform ideal counting at index \(p^{14}\)]{Non-uniform ideal counting in two-generator free nilpotent Lie rings}
\author{Marcus du Sautoy}\address{Mathematical Institute, University of Oxford, Oxford OX2 6GG, United Kingdom}\email{marcus.dusautoy@maths.ox.ac.uk}
\author{Seungjai Lee}\address{Department of Mathematics, Incheon National University, Incheon 22012, South Korea}\email{seungjai.lee@inu.ac.kr}
\date{\today}
\begin{document}
\begin{abstract}
We show that the normal subgroup zeta function of the free nilpotent group
$F_{8,2}$ of class eight on two generators is not finitely uniform.
More precisely, the number of its normal subgroups of index $p^{14}$
cannot be given, for all sufficiently large primes, by finitely many
rational functions of $p$. The new obstruction arises from the Frobenius traces of a genus-two curve, which occur with a nonzero polynomial coefficient in the enumeration. This strengthens the counterexample to the
uniformity conjecture of Grunewald, Segal, and Smith obtained at index
$p^{13}$.
\end{abstract}
\maketitle

\section{Introduction}
\subsection{Zeta functions of free nilpotent groups and their uniformity}

Let $G$ be a finitely generated torsion-free nilpotent group
(a $\mathfrak{T}$-group for short). In their seminal paper \cite{GSS},
Grunewald, Segal and Smith introduced the \emph{normal subgroup zeta
function} of $G$,
\[
 \zeta_G^{\triangleleft}(s)
 =\sum_{m=1}^{\infty}a_m^{\triangleleft}(G)m^{-s}
 =\prod_p\zeta_{G,p}^{\triangleleft}(s),
 \qquad
 \zeta_{G,p}^{\triangleleft}(s)
 =\sum_{i=0}^{\infty}a_{p^i}^{\triangleleft}(G)p^{-is},
\]
where $a_m^{\triangleleft}(G)$ is the number of normal subgroups of
index $m$ in $G$. For each prime $p$, the local factor is a rational
function in $p^{-s}$ \cite[Theorem~1]{GSS}. The \emph{uniformity
problem} asks how this rational function varies with $p$.

\begin{dfn}
We say that $\zeta_G^{\triangleleft}(s)$ is \emph{finitely uniform}
if there exist $W_1,\ldots,W_k\in\Q(X,Y)$ such that, for each prime
$p$, the local factor is $W_i(p,p^{-s})$ for some $i$. It is
\emph{uniform} if a single rational function gives the local factors
for all sufficiently large primes, and \emph{non-uniform} if it is not
finitely uniform. Following \cite[Definition~1.1]{rforc}, we call it a
\emph{rational function on residue classes} (RFORC) if there exist
$M\geq1$ and $W_1,\ldots,W_M\in\Q(X,Y)$ such that, for all sufficiently
large primes $p$,
\[
 \zeta_{G,p}^{\triangleleft}(s)=W_i(p,p^{-s})
 \qquad\text{whenever }p\equiv i\pmod M.
\]
\end{dfn}

Free nilpotent groups occupied a special place in the original formulation
of the uniformity problem. Let $F_{c,d}$ denote the free nilpotent
group of class $c$ on $d$ generators. Grunewald, Segal and Smith
conjectured that a single rational function $W_{c,d}(X,Y)$ gives the
local normal subgroup zeta functions of $F_{c,d}$ for every prime
$p>c$ \cite[p.~188, Conjecture]{GSS}. They established uniformity in
classes one and two \cite[Proposition~1.1 and Theorem~2]{GSS}, and
Woodward obtained a uniform formula for $F_{3,2}$ \cite[Theorem~3.9]{Woodward/05}.

For a long time, this conjecture seemed plausible. In particular, the first author asserted in \cite[Proposition~5.17(b)]{duSautoy2000}, and again in \cite[Proposition~3.19(b)]{duS-ennui/02}, that the conjecture holds for two generators in every class.

In the recent article \cite{announcement13}, by analyzing $a_{p^{13}}^{\triangleleft}(F_{8,2})$ we showed that the conjecture is not true for
$F_{8,2}$. In fact, we showed $\zeta_{F_{8,2}}^{\triangleleft}(s)$ is not RFORC
\cite[Theorem A]{announcement13}. Still, our proof left open the question whether $\zeta_{F_{8,2}}^{\triangleleft}(s)$ is finitely uniform.

In this announcement article, we examine the
next coefficient $a_{p^{14}}^{\triangleleft}(F_{8,2})$ and settle this question completely. 

\begin{mainthm}\label{thm:non_uniform}
The normal subgroup zeta function $\zeta_{F_{8,2}}^{\triangleleft}(s)$
		is non-uniform. More precisely, for every finite collection
		$W_1,\ldots,W_k\in\Q(X,Y)$ there are infinitely many primes $p$ for
		which
		\[
		\zeta_{F_{8,2},p}^{\triangleleft}(s)\ne W_i(p,p^{-s})
		\qquad (1\leq i\leq k).
		\]
\end{mainthm}

The failure of finite uniformity is visible at index $p^{14}$.  For a prime power $q=p^r$,
write
\begin{equation}\label{eq:f}
 f(z)=4z^3-10z^2-6z+9,
 \qquad N_q=\#\{z\in\F_q:f(z)=0\}.
\end{equation}

For odd $q$, let $\chi_q$ be the quadratic character of $\F_q$, with $\chi_q(0)=0$, and put
\begin{equation}\label{eq:sextic}
\begin{aligned}
 D(u)={}&1764u^6+6132u^5-12311u^4-93188u^3-179804u^2-151488u-48384,\\
 G_q={}&q+2+\sum_{u\in\F_q}\chi_q(D(u)).
\end{aligned}
\end{equation}
Also, let $C$ be the smooth projective model of $y^2=D(u)$ over $\Q$.
The sextic $D$ is square-free, so $C$ has genus two.
For $p\nmid 42\operatorname{disc}(D)$ the reduction has two
$\F_q$-rational points at infinity, since the leading coefficient
of $D$ is $42^2$. Thus $G_q=|C(\Fq)|$.

\begin{mainthm}\label{thm:p14_nonporc}
For all sufficiently large primes $p$,
\begin{equation}\label{eq:p14.Zp}
\begin{aligned}
a_{p^{14}}^{\triangleleft}(F_{8,2})
={}&P(p)
 +p^{19}(p^2-1)(2p-1)\bigl(G_p-\chi_p(2)\bigr)\\
 &+p^{20}(p^2-1)^2\chi_p(241)+p^{17}(p^2-1)A(p)N_p,
\end{aligned}
\end{equation}
where $P\in\Z[X]$ is given in~\eqref{eq:Pord} and
\[
 A(X)=X^6+2X^5+3X^4-X^3+X^2-3X+1.
\]
For every finite list $R_1,\ldots,R_k\in\Q(X)$, there are infinitely
many primes $p$ for which $a_{p^{14}}^{\triangleleft}(F_{8,2})$ differs
from every $R_i(p)$.
\end{mainthm}

Like \cite{announcement13}, what led us to examine index $p^{14}$ was again the much simpler
	problem of counting graded ideals over finite fields. We first
	encountered the cubic $f$ in codimension thirteen. In codimension
	fourteen the bracket conditions gave, in addition, the curve $C$.
	Since a quotient of dimension fourteen over $\Fp$ has order $p^{14}$,
	we looked for the same dependence on $N_p$ and $G_p$ among ideals of
	this index over $\Zp$. Theorem~\ref{thm:p14_nonporc} shows that both
	terms survive in the sum over all such ideals.

\subsection{Zeta functions of free nilpotent Lie algebras and their approximations}\label{sec:approximations}

The finite-field approximation mentioned above combines two approaches to
counting ideals in nilpotent Lie rings. For a Lie algebra $L$ free of
finite rank over a commutative ring $R$, its ideal zeta function
$\zeta_L^{\triangleleft}(s)$ counts the $R$-ideals of finite index.
We write $a_m^{\triangleleft}(L)$ for the number of such ideals of
index $m$. By the Mal'cev correspondence, the local normal subgroup
zeta function of a $\mathfrak{T}$-group agrees, for all but finitely
many primes, with the local ideal zeta function of its associated Lie
ring \cite[Theorem~4.1]{GSS}. In particular, if $\mff_{c,d}(R)$
denotes the free nilpotent $R$-Lie algebra of class $c$ on $d$
generators, then
\[
 \zeta_{F_{c,d},p}^{\triangleleft}(s)
 =\zeta_{\mff_{c,d}(\Zp)}^{\triangleleft}(s)
\]
for all sufficiently large $p$.

Computing the local factors on the right is difficult in higher
nilpotency class. Voll and the second author \cite{gradedlocal}
studied an approximation that counts graded ideals. For a nilpotent
$R$-Lie algebra $L$ of class $c$, let
$L^{(i)}=\gamma_i(L)/\gamma_{i+1}(L)$ be the successive quotients
of its lower central series. The \emph{associated graded Lie algebra}
is $\grL=\bigoplus_{i=1}^c L^{(i)}$. An ideal $I$ of $\grL$ is
\emph{graded} or \emph{homogeneous} if
$I=\bigoplus_{i=1}^c(I\cap L^{(i)})$. Writing
$I\triangleleft_{\gr}\grL$ for a graded ideal of finite index, we
define the \emph{graded ideal zeta function} of $L$ by
\begin{equation}\label{def:graded.ideal.z.f.}
\zeta_{L}^{\triangleleft_{\gr}}(s)=\sum_{I\triangleleft_{\gr}\grL}|\grL:I|^{-s}.
\end{equation}
For $\mff_{c,d}(R)$ this is the grading by bracket length. Voll and
the second author obtained uniform graded ideal zeta functions for
$\mff_{3,3}(\Z)$ and $\mff_{4,2}(\Z)$
\cite[Theorem~1.1 and Proposition~5.3]{gradedlocal}.

A second approximation passes to the residue field. In an
eight-dimensional example studied by the second author, the number of
roots of $X^3-2$ modulo $p$ occurs both in the ideal zeta function
over $\F_p$ and in the local ideal zeta function over $\Zp$
\cite[Theorem~4.5]{Lee/25}.

We combine these approaches as follows. Let $\mcO_{\mfp}$ be the
completion of the ring of integers $\mcO$ of a number field at a
nonzero prime ideal $\mfp$, with residue field $\Fq=\mcO/\mfp$.
Put $L=\mff_{c,2}(\mcO_{\mfp})$, so that
$L/\mfp L\simeq\mff_{c,2}(\Fq)$. Taking inverse images under the
reduction map $L\to L/\mfp L$ gives a bijection between the graded
ideals of codimension $i$ in $L/\mfp L$ and the graded ideals of
index $q^i$ in $L$ containing $\mfp L$. We denote their number by
$a_{q^i}^{\triangleleft_{\gr}}(\mff_{c,2}(\Fq))$. For fixed $c$, we
call the graded ideal zeta function \emph{uniform} over finite fields
if, for each $i$, this number is given by a single polynomial in $q$
for all finite fields of sufficiently large characteristic. For \emph{finite uniformity} we allow a finite list of rational functions of $q$ for each $i$. We recall the following result~\cite[Theorem~C]{announcement13}.

\begin{mainthm}\label{thm:class_7}
For $1\leq c\leq7$, the graded ideal zeta function
$\zeta_{\mff_{c,2}(\Fq)}^{\triangleleft_{\gr}}(s)$ is uniform.
\end{mainthm}

Theorem~\ref{thm:class_7} corrects our earlier assertion that the
class-six coefficient in codimension nine depends on $p\bmod 8$
\cite[Theorems~1.6 and~6.1]{previous}. Correcting a bracket in degree
six gives a polynomial in $q$ for this coefficient in characteristic
greater than five.

\begin{mainthm}\label{thm:class_8}
Over finite fields of sufficiently large characteristic, the number of
graded ideals of $\mff_{8,2}(\Fq)$ in codimension fourteen is
\begin{equation}\label{eq:a14}
\begin{aligned}
 a_{q^{14}}^{\triangleleft_{\gr}}(\mff_{8,2}(\Fq))
 ={}&Q(q)+q^2(q^2-1)G_q+q^2(q-1)(q+1)^2N_q-(q^3-q)(1+\chi_q(2)),
\end{aligned}
\end{equation}
where $Q\in\Z[X]$ is given in~\eqref{eq:P14}. Already over prime
fields, for every finite list $R_1,\ldots,R_k\in\Q(X)$ there are
infinitely many primes $p$ at which the codimension-fourteen coefficient
differs from every $R_i(p)$. Thus the graded ideal zeta function $\zeta_{\mff_{8,2}(\Fq)}^{\triangleleft_{\gr}}(s)$ is not finitely uniform.
\end{mainthm}

To see how the cubic $f$  and the curve $C$ enter the graded count, let $p$ be a sufficiently large prime, put
$L=\mff_{8,2}(\Fq)$, and group the graded ideals $K$ according to the dimensions of $L/K$ in degrees one through eight. The term
$q^2(q-1)(q+1)^2N_q$ comes entirely from the graded ideals $K$ for which $L/K$ has homogeneous components of dimensions $(2,1,2,2,2,2,2,1)$. The curve $C$ occurs in the  graded ideals $H$ for which $L/H$ has homogeneous components of dimensions 
$(2,1,2,2,3,2,1,1)$. 

The polynomials in Theorems~\ref{thm:class_8} and~\ref{thm:p14_nonporc}
are
\begin{equation}\label{eq:P14}
\begin{aligned}
 Q(X)={}&2X^{14}+6X^{13}+16X^{12}+35X^{11}+67X^{10}
                 +113X^9+170X^8\\
             &+222X^7+269X^6+315X^5+349X^4+304X^3
                 +196X^2+92X+34 ,
\end{aligned}
\end{equation}
\begin{equation}\label{eq:Pord}
\begin{aligned}
 P(X)={}&3X^{28}+19X^{27}+72X^{26}+225X^{25}
                        +590X^{24}+1085X^{23}\\
 &+1566X^{22}+1737X^{21}+1365X^{20}+1062X^{19}+908X^{18}+568X^{17}\\
 &+328X^{16}+189X^{15}+171X^{14}+162X^{13}+93X^{12}+49X^{11}+41X^{10}\\
 &+30X^9+22X^8+15X^7+11X^6+7X^5+5X^4+3X^3+2X^2+X+1 .
\end{aligned}
\end{equation}

\subsection{Quotients up to isomorphism and Higman's PORC conjecture}
Recall that a function of
$p$ is \emph{Polynomial On Residue Classes} (PORC) if, for some $M\geq1$, it agrees on each residue class modulo $M$ with a polynomial in $p$ with rational coefficients.
In \cite{duSautoy2000} the first author established a strong connection between zeta functions of free nilpotent groups and the question of counting $p$-groups. Let $g_n(p)$ denote the number of isomorphism classes of groups of
order $p^n$. In 1960, Higman conjectured that $g_n(p)$ is PORC for each fixed
$n$ \cite{Higman/1960}, which is now known as Higman's PORC conjecture. 

As in \cite{announcement13}, we first count the naturally graded Lie algebras up to isomorphism. A nilpotent Lie algebra is \emph{naturally graded} if it is isomorphic to the graded Lie algebra associated to its lower central series. Write $\epsilon_d^+=1$ if $p\equiv1\pmod d$ and $\epsilon_d^+=0$ otherwise. Define $\epsilon_d^-$ similarly with $-1$ in place of $1$.

\begin{mainthm}\label{thm:graded-orbits}
For all sufficiently large primes $p$, the number of isomorphism
classes of two-generator naturally graded Lie algebras over $\F_p$
of dimension fourteen and nilpotency class eight is
\begin{equation}\label{eq:exactorbit}
\begin{aligned}
 E_{14}(p)={}&3p^4+16p^3+81p^2+276p+488+(2p+14)\epsilon_3^++4\epsilon_4^++4\epsilon_5^+\\
 &+pG_p+(p+1)^2N_p+\chi_p(30)-\chi_p(2).
\end{aligned}
\end{equation}
For every finite list $R_1,\ldots,R_k\in\Q(X)$, there are infinitely
many primes $p$ for which $E_{14}(p)$ differs from every $R_i(p)$.
In particular, $E_{14}(p)$ is not PORC.
\end{mainthm}

For $p>8$ the Lazard correspondence identifies these algebras with
the two-generator groups of order $p^{14}$, exponent $p$ and class
eight whose Lazard Lie algebra is naturally graded \cite{lazard}.
Theorem~\ref{thm:graded-orbits} therefore counts an explicitly
specified family in Higman's $g_{14}(p)$.

\begin{mainthm}\label{thm:all-orbits}
Let $F_{14}(p)$ be the number of isomorphism classes of two-generated
groups $G$ of order $p^{14}$, exponent $p$, and class at most eight
for which $\log(G)$ is naturally graded. For all sufficiently large
primes $p$ we have $F_{14}(p)=E_{14}(p)+L_{14}(p)$, where
\begin{equation}\label{eq:lower}
\begin{aligned}
 L_{14}(p)={}&2p^{11}+6p^{10}+18p^9+41p^8+85p^7+155p^6+262p^5+409p^4+644p^3+1025p^2+1427p\\&+1127+(4p^3+62p^2+236p+282)\epsilon_3^+
    +(6p^2+42p+90)\epsilon_4^++(4p+24)\epsilon_5^++4\epsilon_5^- .
\end{aligned}
\end{equation}
In particular, $F_{14}(p)$ is not PORC.
\end{mainthm}
Of course, the possibility of cancellation with contributions from the remaining isomorphism classes prevents us from drawing a conclusion about Higman's PORC conjecture itself yet.

A full account of the proofs and computations announced here is in preparation.

\section{The curve $C$ and variation with the prime}\label{sec:arithmetic}
The non-PORC behaviour of $N_p$ was already observed in \cite{announcement13}. 	For each $m\geq1$, both $N_p=0$ and $N_p=3$ occur for infinitely
	many primes $p\equiv1\pmod m$ \cite[Proposition~2.1]{announcement13}.

For the curve $C$ we need a different observation. In what follows
	$p\nmid42\operatorname{disc}(D)$ and $q=p^r$. Write
	\[
	t_q=q+1-G_q=q+1-|C(\Fq)|.
	\] This is the Frobenius trace on the
Tate module of the Jacobian of $C$, with $|t_p|\le4\sqrt p$.

\begin{pro}\label{prop:trace}
		The integers $t_p$ are unbounded in absolute value as $p$ varies.
	\end{pro}
\begin{proof}
	Suppose that all \(t_p\) lie in a finite set \(S\subseteq\mathbb Z\).
	Fix \(p\), put \(s_r=t_{p^r}\) for \(1\leq r\leq4\), and choose a prime
	\(\ell\ne p\) such that
	\[
	\ell>\max_{\substack{1\leq r\leq4\\ a\in S}} |s_r-a|.
	\]
	
	Let \(J=\operatorname{Jac}(C)\) be the Jacobian of $C$, and let \(g\) represent arithmetic
	Frobenius at \(p\) in
	\(\operatorname{Gal}(\mathbb Q(J[\ell])/\mathbb Q)\).
	 Since $J$ has good reduction
at $p$, the action of the Galois group on $J[\ell]$ is
unramified at $p$, and reduction identifies $J[\ell]$ with
the $\ell$-torsion of the reduced Jacobian
\cite[Proposition~20.7]{MilneAV}.
	By the point count formula for $C$
\cite[Theorem~11.1]{MilneJac}, we have
\[
 \operatorname{tr}(g^r\mid J[\ell])\equiv s_r\pmod\ell.
\]
	For each $1\leq r\leq4$, Chebotarev's theorem
\cite[Chapter~VII, Theorem~13.4]{Neukirch/99}
gives a prime $p_r\nmid42\ell\operatorname{disc}(D)$
whose Frobenius is conjugate to $g^r$. Thus \(t_{p_r}\equiv s_r\pmod{\ell}\). Since \(t_{p_r}\in S\),
	the choice of \(\ell\) forces \(s_r=t_{p_r}\in S\).
	
	Frobenius on \(T_\ell J\) has determinant \(p^2\)
	\cite[Proposition~12.9 and \S19]{MilneAV}. Newton's identities therefore give
	\[
	24p^2=s_1^4-6s_1^2s_2+3s_2^2+8s_1s_3-6s_4.
	\]
	As \(p\) varies, the right-hand side takes only finitely many values,
	a contradiction.
\end{proof}

No finite list of rational functions of $p$ can therefore give
$t_p$ for all sufficiently large primes. Indeed, a rational
function unbounded at infinity grows at least linearly in
absolute value. By the bound $|t_p|\leq 4\sqrt p$, it can agree
with $t_p$ for only finitely many primes. The remaining functions
in the list are bounded at infinity, contrary to
Proposition~\ref{prop:trace}.

Now substitute $G_p=p+1-t_p$ in~\eqref{eq:p14.Zp}. We obtain
	\[
	a_{p^{14}}^{\triangleleft}(F_{8,2})
	=P_i(p)-p^{19}(p^2-1)(2p-1)t_p,
	\]
	where $P_i$ is one of finitely many polynomials, since $N_p$,
	$\chi_p(2)$ and $\chi_p(241)$ take only finitely many values.
	A finite list of rational functions for the left hand side would
	therefore give such a list for $t_p$. This proves the last assertion
	of Theorem~\ref{thm:p14_nonporc}. The same argument also holds for Theorem \ref{thm:class_8}, \ref{thm:graded-orbits}, and  \ref{thm:all-orbits} at $q=p$.

For Theorem \ref{thm:non_uniform}, 	suppose that a finite list of rational functions
$W_i(X,Y)$ gave the local factors for all sufficiently large
primes $p$. Expand each
	$W_i(X,Y)$ as a Laurent series in $Y$ over $\Q(X)$. Apart from
	finitely many primes this expansion specializes at $X=p$ to that
	of $W_i(p,Y)$, since the first nonzero coefficient of the denominator
	remains nonzero. A local factor is regular at $Y=0$. Taking the
	coefficient of $Y^{14}$ would therefore give a finite list of rational
	functions for $a_{p^{14}}^{\triangleleft}(F_{8,2})$, a contradiction. This proves
	Theorem~\ref{thm:non_uniform}.

\subsection*{AI Declaration}
The authors used ChatGPT 6.3 Astra in developing mathematical arguments and running
verification programs. Codex was used in carrying out the symbolic and finite-field calculations.

\providecommand{\bysame}{\leavevmode\hbox to3em{\hrulefill}\thinspace}
\providecommand{\MR}{\relax\ifhmode\unskip\space\fi MR }
\providecommand{\MRhref}[2]{%
  \href{http://www.ams.org/mathscinet-getitem?mr=#1}{#2}
}
\providecommand{\href}[2]{#2}

\end{document}